\documentclass[11pt,a4paper,reqno]{amsart}

\usepackage[a4paper,margin=27mm]{geometry}
\usepackage[T1]{fontenc}
\usepackage[utf8]{inputenc}
\usepackage{lmodern}
\usepackage{mathtools,amssymb}
\usepackage[nopatch=footnote]{microtype}
\usepackage{xcolor}

\usepackage[
  colorlinks=true,
  linkcolor=blue,
  citecolor=green!60!black,
  urlcolor=magenta,
  filecolor=cyan
]{hyperref}

\hypersetup{
  pdftitle={Fourth Moments of Trigonometric Polynomials with Square Frequencies}
}

\theoremstyle{plain}
\newtheorem{theorem}{Theorem}[section]
\newtheorem{lemma}[theorem]{Lemma}
\newtheorem{proposition}[theorem]{Proposition}

\theoremstyle{remark}
\newtheorem{remark}[theorem]{Remark}

\numberwithin{equation}{section}

\newcommand{\e}{\mathrm e}
\newcommand{\T}{\mathbb T}
\newcommand{\N}{\mathbb N}
\newcommand{\Z}{\mathbb Z}
\newcommand{\R}{\mathbb R}
\DeclareMathOperator{\supp}{supp}

\allowdisplaybreaks[2]

\title[Fourth moments of trigonometric polynomials with square frequencies]
{Fourth moments of trigonometric polynomials with square frequencies}

\author{Ming Wang}
\address{School of Mathematics and Statistics, HNP-LAMA,
Central South University, Changsha, Hunan 410083, P.R. China}
\email{m.wang@csu.edu.cn}

\author{Yuanjia Xiong}
\address{School of Mathematics and Statistics, HNP-LAMA,
Central South University, Changsha, Hunan 410083, P.R. China}
\email{xiongyuanjia@csu.edu.cn}



\begin{document}

\begin{abstract}
For arbitrary complex coefficients \(a_n\) and every integer \(N\geq2\),
we prove that
\[
\left\|\sum_{n=1}^{N} a_n e^{2\pi i n^2 t}\right\|_4
\lesssim
(\log N)^{1/4}
\left(\sum_{n=1}^{N}|a_n|^2\right)^{1/2}.
\]
The logarithmic exponent \(1/4\) is optimal.
For every integer \(N\geq1\) and every \(0<\gamma<1\), we also prove
that
\[
\left\|\sum_{N\leq n\leq N+N^\gamma} a_n e^{2\pi i n^2 t}\right\|_4
\lesssim
(1-\gamma)^{-1/4}
\left(\sum_{N\leq n\leq N+N^\gamma}|a_n|^2\right)^{1/2}.
\]
The order \((1-\gamma)^{-1/4}\)
 is sharp as \(\gamma\to1^-\) for the best constant uniform in \(N\).
Both upper bounds follow from a local estimate with explicit
dependence on the location and length of the interval
containing the indices \(n\).
\end{abstract}
\maketitle
\section{Introduction}\label{sec:introduction}
\subsection{Main results}
Write $\T=\R/\Z$, $\e(t)=\exp(2\pi\mathrm{i}t)$, and
$\N=\{1,2,\ldots\}$.  For a set \(A\subset\mathbb Z\) and \(2\leq p<\infty\),
let \(K_p(A)\) be the least constant such that
\begin{equation}\label{eq:2-p}
    \|f\|_p\leq K_p(A)\|f\|_2
\end{equation}
for every trigonometric polynomial
\(f(t)=\sum_{n\in A}a_n\e(nt)\) with finitely supported complex coefficients. Here,
\(\|f\|_p=(\int_{\mathbb T}|f(t)|^p\,dt)^{1/p}\).
For \(p>2\), the set \(A\) is a \emph{\(\Lambda(p)\) set} if
\(K_p(A)<\infty\).
For \(N\in\N\) and \(0<\gamma<1\), let
\[
 Q=\{n^2:n\in\N\},\quad
Q_N=Q\cap[1,N^2],\quad
Q_{N,\gamma}=Q\cap[N^2,(N+N^\gamma)^2].
\]
For a square frequency \(n^2\), we call the positive index \(n\) a \emph{root}.

We write \(A\lesssim B\) and \(A\gtrsim B\) if
\(A\leq CB\) and \(A\geq cB\), respectively, for some
absolute constants \(C,c>0\). We also write
\(A\approx B\) if both inequalities hold. Subscripts indicate the parameters on which the implied constants
may depend.

The following theorems prove the logarithmic and short-interval estimates
formulated in \cite[Conjectures~16 and~19]{CG07}
(see also \cite[Conjectures~1.2 and~1.3]{Gab24}).
The first conjecture is attributed to Bourgain and the
second originates in the question of Cilleruelo and
C\'ordoba~\cite{CC92}.

\begin{theorem}
\label{thm:bourgain}
For every integer \(N\ge2\) and every trigonometric polynomial
\(f\) with frequencies in \(Q_N\), we have
\begin{equation}\label{eq:bourgain-cor}
  \|f\|_4\le 100(\log N)^{1/4}\|f\|_2.
\end{equation}
The logarithmic exponent \(1/4\) is optimal.
\end{theorem}

\begin{theorem}
\label{thm:short}
For every integer \(N\ge1\), every \(0<\gamma<1\), and every
trigonometric polynomial \(f\) with frequencies in \(Q_{N,\gamma}\),
we have
\begin{equation}\label{eq:short-cor}
  \|f\|_4\le 16(1-\gamma)^{-1/4}\|f\|_2.
\end{equation}
\end{theorem}

\begin{remark}\label{rem:scope}

The dependence on \(\gamma\) in \eqref{eq:short-cor}
is sharp as \(\gamma\to1^-\), as follows from an
equal-coefficient estimate of Cilleruelo and
Granville~\cite[Section~6]{CG07}. For integers $N\ge2$ and $1\le H\le N$,
the sum $S_{N,H}(t)=\sum_{n=N}^{N+H}\e(n^2t)$ satisfies
\[
 \|S_{N,H}\|_4^4\approx H^2+\frac{H^3\log N}{N},
 \qquad \|S_{N,H}\|_2^2\approx H.
\]
 Let $\varepsilon=1-\gamma\in(0,1/4]$,
choose $N=\lceil\exp(2/\varepsilon)\rceil$ and
$H=\lfloor N^{1-\varepsilon}\rfloor$. Then, uniformly in $\varepsilon$,
$H\approx N^{1-\varepsilon}$, $N^{-\varepsilon}\approx 1$, and
$\log N\approx\varepsilon^{-1}$. Hence
\[
K_4(Q_{N,\gamma})^4
\gtrsim \frac{H^2+H^3\log N/N}{H^2}
\gtrsim \frac{H\log N}{N}
\approx \frac1\varepsilon.
\]
Together with Theorem~\ref{thm:short}, this gives
$\sup_{N\ge1}K_4(Q_{N,\gamma})\approx(1-\gamma)^{-1/4}$ as
$\gamma\to1^-$. 
\end{remark}

\subsection{Background and related developments}

Rudin~\cite{Rud60} showed that, for every \(\Lambda(p)\)
set \(A\), there is a constant \(C_{A,p}\) such that
every arithmetic progression of \(L\) terms contains
at most \(C_{A,p}L^{2/p}\) elements of \(A\).
If \(Q\) were a \(\Lambda(p)\) set, applying this bound
to \(\{1,\ldots,N^2\}\) would give
\(N\le C_{Q,p}N^{4/p}\) for every \(N\ge1\).
Letting \(N\to\infty\) rules this out when \(p>4\).
At the endpoint $p=4$, he also showed that $Q$ is not a
$\Lambda(4)$ set. For \(2<p<4\), however, \(Q\) is conjectured to be a
\(\Lambda(p)\) set.
As noted by Gabdullin~\cite{Gab24}, the distribution estimate
of Jurkat and Van Horne~\cite{JVH81} gives
\[
  \left\|\sum_{n=1}^{N}\e(n^2t)\right\|_p \approx_p N^{1/2}.
\]
More generally, C\'ordoba~\cite{Cor80} proved \eqref{eq:2-p}
with a constant depending only on \(p\) for polynomials
\(f(t)=\sum_{n=1}^{N}a_n\e(n^2t)\) whose coefficients are
positive and nonincreasing.

Bourgain~\cite[(1.7)]{Bou89} proved the lower bound
\begin{equation}\label{eq:bourgain-lower}
\left\|\sum_{n=1}^N\e(n^2t)\right\|_4
\gtrsim N^{1/2}(\log N)^{1/4}
\qquad(N\ge2).
\end{equation}
This also shows that \(Q\) is not a \(\Lambda(4)\) set.
He further obtained the bounds~\cite[(1.9)]{Bou89}
\begin{equation}\label{bourgain-upper}
  (\log N)^{1/4}
  \lesssim K_4(\{n^2:1\le n\le N\})
  \lesssim \exp\left(C\frac{\log N}{\log\log N}\right).
\end{equation}
Cilleruelo and Granville~\cite[Conjecture~16]{CG07}
formulated the following logarithmic conjecture,
which they attributed to Bourgain (see also Gabdullin~\cite[Conjecture~1.2]{Gab24}): there exists
\(\delta>0\) such that
\begin{equation}\label{eq:bourgain-question}
 \left\|\sum_{n=1}^Na_n\e(n^2t)\right\|_4
 \le C(\log N)^\delta
 \left(\sum_{n=1}^N|a_n|^2\right)^{1/2}
 \qquad(N\ge2).
\end{equation}
The lower bound \eqref{eq:bourgain-lower} forces \(\delta\geq1/4\).
An example with positive, strictly decreasing coefficients
also forces \(\delta\geq1/4\).
Indeed, for \(a_n=n^{-2s}\) with \(0<s<1/4\) fixed, the estimate of
Eceizabarrena and Vila\c{c}a Da Rocha~\cite[Theorem~4.4]{EDR22}
and Parseval's identity give
\[
  \left\|\sum_{n=1}^N a_n\e(n^2t)\right\|_4
  \approx_s (\log N)^{1/4}
  \left(\sum_{n=1}^N |a_n|^2\right)^{1/2}
  \qquad (N\ge2).
\]
Theorem~\ref{thm:bourgain} establishes
\eqref{eq:bourgain-question} with the optimal exponent
\(\delta=1/4\) for arbitrary complex coefficients.

Let \(A\) be a finite set of squares of positive integers with
\(|A|\ge 2\), and let \(f_A(t)=\sum_{m\in A}\e(mt)\).
The additive energy of \(A\) is
\[
  E(A)=\#\{(r,s,u,v)\in A^4:r+s=u+v\}.
\]
By Parseval's identity, \(E(A)=\|f_A\|_4^4\) and
\(\|f_A\|_2^2=|A|\).
Chang~\cite{Cha04} asked whether, for every \(\varepsilon>0\),
the estimate
\begin{equation}\label{eq:chang-question}
  E(A)\lesssim_\varepsilon |A|^{2+\varepsilon}
\end{equation}
holds uniformly over all such sets \(A\).
In the same paper, Chang proved that, for every \(\varepsilon>0\),
\[
  E(A)\lesssim_\varepsilon
  \frac{|A|^3}{(\log |A|)^{1/12-\varepsilon}}.
\]
Sanders~\cite{San12} subsequently improved this bound to
\[
  E(A)\lesssim
  \frac{|A|^3}{\exp\!\bigl(c(\log |A|)^{c'}\bigr)},
\]
where \(c,c'>0\) are absolute constants.
If \(A\subset Q_N\), then by
Theorem~\ref{thm:bourgain} we have
\[
  E(A)=\|f_A\|_4^4
  \lesssim (\log N)\|f_A\|_2^4
  = |A|^2\log N.
\]
In particular, if \(N\le |A|^B\) for some fixed \(B>0\), then
\(  E(A)\lesssim_B |A|^2\log |A|.\)
For such sets \(A\), Bourgain's upper bound in~\eqref{bourgain-upper}
already implies \eqref{eq:chang-question}, while
Theorem~\ref{thm:bourgain} gives the sharper estimate above.
However, Chang's question remains open for arbitrary finite sets
of squares.

In a remarkable recent paper, Deng, Fan, Guo, Guo and
Luo~\cite{DFGGL26} established a sharp weak \(L^6\)
Strichartz estimate with no derivative loss on the one-dimensional torus.
For the quadratic exponential sum \(  \mathcal E_a(x,t)=\sum_{n=1}^N a_n\e(nx+n^2t),\)
they proved the spacetime estimate
\begin{equation}\label{eq:weak-l6}
  \|\mathcal E_a\|_{L^{6,\infty}(\mathbb T^2)}
  \lesssim \left(\sum_{n=1}^N |a_n|^2\right)^{1/2}
\end{equation}
uniformly in \(N\).
Let \(I=[-1/(6N),1/(6N)]\) and set
\(m_n=|I|^{-1}\int_I \e(nx)\,dx\) for \(1\le n\le N\).
Since \(I\) is symmetric about zero and \(\cos(2\pi nx)\ge 1/2\)
for \(x\in I\) and \(1\le n\le N\), we have \(m_n\ge 1/2\).
Taking \(b_n=a_n/m_n\), we obtain \(|b_n|\le 2|a_n|\) and
\[
  \frac{1}{|I|}\int_I \mathcal E_b(x,t)\,dx
  = \sum_{n=1}^N b_n\e(n^2t)
    \left(\frac{1}{|I|}\int_I \e(nx)\,dx\right)
  = \mathcal E_a(0,t).
\]
Applying Parseval's identity in \(t\) and integrating over \(x\in I\)
gives
\begin{equation}\label{eq:l2}
  \|\mathcal E_b\|_{L^2(I\times\mathbb T)}^2
  = \int_I\sum_{n=1}^N |b_n\e(nx)|^2\,dx
  = |I|\sum_{n=1}^N |b_n|^2.
\end{equation}
By H\"older's inequality and interpolation between
\eqref{eq:l2} and \eqref{eq:weak-l6}, we obtain
\[
\|\mathcal E_a(0,\cdot)\|_4 \le |I|^{-1/4}\|\mathcal E_b\|_{L^4(I\times\mathbb T)} \lesssim |I|^{-1/8}\left(\sum_{n=1}^N |b_n|^2\right)^{1/2} \lesssim N^{1/8}\left(\sum_{n=1}^N |a_n|^2\right)^{1/2},
\]
where the last inequality uses \(|I|=(3N)^{-1}\) and
\(|b_n|\le 2|a_n|\).
This argument does not yield the optimal logarithmic factor
\((\log N)^{1/4}\) for the estimate in \eqref{eq:bourgain-question}.

Cilleruelo and C\'ordoba~\cite[Theorem~2]{CC92}
proved that, for equal coefficients, whenever
\(1/2<\gamma<1\) and \(\varepsilon>0\),
\[
 \left\|\sum_{N\le n\le N+N^\gamma}\e(n^2t)\right\|_4^4
 =2N^{2\gamma}
   +O_{\gamma,\varepsilon}\!\left(N^{3\gamma-1+\varepsilon}\right).
\]
Choosing \(\varepsilon=(1-\gamma)/2\) gives a bound for the
normalized fourth moment that is uniform in \(N\) and depends
only on \(\gamma\). They asked whether
their short-interval estimate extends to arbitrary
coefficients. Cilleruelo and Granville~\cite[Conjecture~19]{CG07} later restated
this question as the following conjecture
(see also Gabdullin~\cite[Conjecture~1.3]{Gab24}).
For every \(0<\gamma<1\), there exists a constant
\(C_\gamma>0\) such that, for every \(N\geq1\),
\begin{equation}\label{eq:short-conjecture}
\left\|\sum_{N\leq n\leq N+N^\gamma}
a_n\e(n^2t)\right\|_4
\leq C_\gamma
\left(\sum_{N\leq n\leq N+N^\gamma}|a_n|^2\right)^{1/2}.
\end{equation} 

Recall that a set \(S\subset\mathbb Z\) is a Sidon set if the only
solutions to \(a+b=c+d\) in \(S^4\) are the trivial ones, namely
those for which \(\{a,b\}=\{c,d\}\).
For every Sidon set \(S\), Parseval's identity gives
\(K_4(S)\le 2^{1/4}\). Gabdullin~\cite[Proposition~4.1]{Gab24} showed that
\(\{n^2:N\le n\le N+\sqrt{8N}\}\) is a Sidon set for every positive
integer \(N\), thereby establishing \eqref{eq:short-conjecture}
for \(0<\gamma\le 1/2\) with \(C_\gamma=2^{1/4}\).
Gabdullin also recorded a construction of Kalmynin giving a nontrivial
square-sum relation in \([N,N+\sqrt{8N}+3]\) for infinitely many \(N\). Thus \(\sqrt{8}\) is the largest constant \(C\) for which
\(\{n^2:N\le n\le N+C\sqrt{N}\}\) is a Sidon set
for every positive integer \(N\).

Garaev, Garayev and Konyagin~\cite[Theorem~2.1]{GGK26} further proved
that for every positive integer \(N\), the set
\(\{n^2:N\le n<N+\sqrt{8N+8}+2\}\) is a Sidon set. Their Theorem~2.3 also shows that, for every fixed \(c>\sqrt{8}\),
the set \(\{n^2:N\le n\le N+c\sqrt{N}\}\) is not a Sidon set
for all sufficiently large \(N\). For each fixed \(1/2<\gamma<1\) and all sufficiently large \(N\),
\(Q_{N,\gamma}\) contains \(\{n^2:N\le n\le N+c\sqrt{N}\}\)
and hence is not a Sidon set.
To establish \eqref{eq:short-conjecture} for such \(\gamma\), one must
therefore bound the weighted contribution of the nontrivial solutions
to \(n_1^2+n_2^2=n_3^2+n_4^2\) uniformly in \(N\).

Gabdullin~\cite[Theorem~1.4]{Gab24} proved
\eqref{eq:short-conjecture} for
\(0<\gamma<\gamma_0=(\sqrt5-1)/2\).
The proof uses a divisor estimate to control the maximal number of
representations of a positive integer as a difference of two squares
with both roots in the given interval.

Our argument estimates the total weighted contribution over all
square differences. For a positive integer \(d\), a
\emph{representation} of \(d\) is an ordered pair of positive
integers \((x,y)\) with \(x<y\) and \(y^2-x^2=d\).
A \emph{pairing} is an unordered pair of distinct representations
of the same \(d\).
Each relation \(\alpha^2+\delta^2=\beta^2+\gamma^2\) with four
distinct roots \(\alpha<\beta<\gamma<\delta\) gives rise to two
such pairings at different square differences. For nonnegative
coefficients, both pairings have weight
\(a_\alpha a_\beta a_\gamma a_\delta\), so we estimate their
contributions together. This yields a local \(L^2\to L^4\) bound
without requiring a uniform bound on the number of representations
of each difference.

Theorem~\ref{thm:short} also has a consequence for the selection of
\(\Lambda(p)\) subsets when \(p>4\). Bourgain~\cite[Theorem~4]{Bou89}
showed that for every nonempty finite set \(A\subset\mathbb Z\) and
every \(2\le q<p\), there is a subset \(B\subset A\) such that
\[
  K_p(B)\lesssim_{p,q}1,\qquad
  |B|\gtrsim_{p,q}K_q(A)^{-2q/p}|A|^{q/p}.
\]
See also Demeter, Jung and Ryou~\cite[Theorem~5.11(a)]{DJR25}.
Taking \(q=2\) and using \(K_2(A)=1\) gives
\(|B|\gtrsim_p |A|^{2/p}\) for every such \(A\).
If \(A\subset Q_{N,\gamma}\), Theorem~\ref{thm:short} gives
\(K_4(A)\lesssim (1-\gamma)^{-1/4}\). Taking \(q=4\), we obtain
a subset \(B\subset A\) satisfying
\[
  K_p(B)\lesssim_p 1,\qquad
  |B|\gtrsim_p (1-\gamma)^{2/p}|A|^{4/p}.
\]
Thus, for fixed \(\gamma\), the exponent of \(|A|\) in the lower bound for \(|B|\) increases from \(2/p\) to \(4/p\).

\subsection{Overview of the proof}

The two main theorems require a local estimate that
retains the dependence on both the location and the
width of the interval containing the roots. For Theorem~\ref{thm:bourgain}, we divide the initial segment into
geometric blocks of width comparable to their location.
For Theorem~\ref{thm:short}, we need to retain the
dependence on the relative width of the interval
\([N,N+N^\gamma]\). These considerations motivate the local estimate stated below.

\begin{proposition}\label{pro:window}
Let \(M,H\) be real numbers with \(1\le H\le M/64\), and let
\(X\subset[M,M+H]\cap\N\) be finite. For any complex
coefficients \((a_n)_{n\in X}\), we have
\begin{equation}\label{eq:window}
 \left\|\sum_{n\in X}a_n\e(n^2t)\right\|_4^4
 \le16\,\frac{\log(2M)}{\log(2M/H)}
             \left(\sum_{n\in X}|a_n|^2\right)^2.
\end{equation}
\end{proposition}

For \(M\ge64\), taking \(H=M/64\) in \eqref{eq:window} gives a
logarithmic loss of order \(\log(2M)\), as needed
in the proof of Theorem~\ref{thm:bourgain}.
For Theorem~\ref{thm:short}, the case \(N^\gamma<64\)
is immediate, since the interval of indices contains at most
\(64\) integers. Otherwise, we split \([N,N+N^\gamma]\) into \(64\) intervals
of equal length and apply Proposition~\ref{pro:window} to
each one. Combining the estimates costs only an absolute factor.

We outline the proof of Proposition~\ref{pro:window} in three steps.
Firstly, a projection argument gives a lower bound for the quadratic
form associated with the logarithmic gcd kernel.
Lemma~\ref{lem:projection} shows that the same lower bound holds
after subtracting a gcd term from the kernel.
Secondly, each square-sum relation involving four distinct roots
gives rise to two pairings, each corresponding to a different
square difference. The two pairings carry the same coefficient
product, so we estimate their contributions together. The two correction terms cancel the common gcd in the
bound from Lemma~\ref{lem:joint-gcd}. The resulting kernel bound
depends only on the sum of the four roots.
Finally, we classify the terms in the kernel sum according to whether
the two representations are identical, share exactly one endpoint,
or have four distinct endpoints. We estimate the first two classes
directly and use the preceding joint estimate for the third.
Combining these upper bounds with the lower bound obtained from
Lemma~\ref{lem:projection} and using \(H\le M/64\), we bound
the total weight of all three classes in terms of the combined
weight of the first two. The elementary estimates for these two
classes and Parseval's identity then give \eqref{eq:window}.

Section~\ref{sec:proofs} derives the two main theorems from
Proposition~\ref{pro:window}. Section~\ref{sec:arithmetic}
establishes the two arithmetic lemmas, and
Section~\ref{sec:local} combines them to prove
Proposition~\ref{pro:window}.

\subsection{Acknowledgments}
This work was partially supported by the National Natural Science Foundation of China (No.~12571260), the Natural Science Foundation of Hunan Province
(No.~2026JJ20012) and the Hunan Basic Science Research Center for Mathematical Analysis (2024JC2002).

During the preparation of this work, the authors used ChatGPT as an interactive discussion tool, with continuous guidance from the authors throughout the research process. The content was thoroughly rewritten, reviewed, and verified by the authors, who take full responsibility for the final manuscript.

\section{Proofs of the main results}\label{sec:proofs}
We now deduce Theorems~\ref{thm:bourgain} and~\ref{thm:short}
separately from Proposition~\ref{pro:window}.

\subsection{Proof of Theorem~\ref{thm:bourgain}}\label{sec:global}
\begin{proof}
Let \(Y\subset\N\) be finite, and let \((c_n)_{n\in Y}\) be
complex coefficients. If \(b_n\ge |c_n|\) for every \(n\in Y\),
then Parseval's identity and the triangle inequality give
\begin{equation}\label{eq:fourth-moment-comparison}
  \left\|\sum_{n\in Y}c_n\e(n^2t)\right\|_4^4
  = \sum_{m\in\Z}
    \left|\sum_{\substack{r,s\in Y\\r^2+s^2=m}}c_rc_s\right|^2
  \le \sum_{m\in\Z}
    \left(\sum_{\substack{r,s\in Y\\r^2+s^2=m}}b_rb_s\right)^2
  = \left\|\sum_{n\in Y}b_n\e(n^2t)\right\|_4^4.
\end{equation}
By Parseval's identity, replacing each \(c_n\) by \(|c_n|\)
preserves the \(L^2\) norm of the trigonometric polynomial.
We may therefore assume that \(a_n\ge0\) for every \(1\le n\le N\).

Set
\[
f(t)=\sum_{n=1}^Na_n\e(n^2t),\qquad
S=\sum_{n=1}^Na_n^2,\qquad
\kappa=\frac{65}{64}.
\]
For $j\ge0$ define
\[
 M_j=8\kappa^j,\qquad
 X_j=\{n\in\Z:1\le n\le N,\ M_j\le n<M_{j+1}\},
\]
and let $X_{-1}=\{1,\ldots,\min(7,N)\}$.
Let \(J=\{-1\}\cup\{j\ge0:X_j\ne\varnothing\}\), so that
the sets \(X_j\), \(j\in J\), partition \(\{1,\ldots,N\}\). For \(j\in J\), let
\[
 f_j(t)=\sum_{n\in X_j}a_n\e(n^2t),\qquad
 S_j=\sum_{n\in X_j}a_n^2.
\]
For \(j=-1\), the Cauchy--Schwarz inequality, Parseval's identity and the fact
that \(N\ge2\) give
\[
  \|f_{-1}\|_4^4
  \le 7S_{-1}\|f_{-1}\|_2^2
  = 7S_{-1}^2 \le 100\log (N)S_{-1}^2.
\]
For $j\geq0$ in $J$, the set $X_j$ has diameter
at most $M_j/64$. If $M_j<64$,
it contains at most one integer, so that \(\|f_j\|_4^4=S_j^2\).
If $M_j\ge64$, Proposition~\ref{pro:window} with \(H=M_j/64\) gives
\(\|f_j\|_4^4\le (16/\log128)\log(2M_j)S_j^2\).
Thus in either case, since \(8\leq M_j\leq N\),
\[ \|f_j\|_4^4\le \frac{16}{\log 128}\log(2M_j)S_j^2\le 100\log (N) S_j^2.\]
Consequently
\begin{equation}\label{eq:sum-local-norms}
 \sum_{j\in J}\|f_j\|_4^2
 \le10(\log N)^{1/2}\sum_{j\in J}S_j=10(\log N)^{1/2}\,S.
\end{equation}

 For $j\in J$ let
\[
 P_j=\sum_{\substack{k\in J\\k<j}}f_k,
 \qquad G_j=f_j(f_j+2P_j).
\]
Using \(f=\sum_{j\in J}f_j\), we obtain
\begin{equation}\label{eq:square-decomposition}
f^2
=\left(\sum_{j\in J}f_j\right)^2
=\sum_{j\in J}f_j
\left(f_j+2\sum_{\substack{k\in J\\k<j}}f_k\right)
=\sum_{j\in J}G_j.
\end{equation}
For $j\ge0$, we have
\[
\operatorname{supp}\widehat f_j
\subset[M_j^2,\kappa^2M_j^2),
\qquad
\operatorname{supp}\widehat P_j
\subset(0,M_j^2).
\] Therefore
\begin{equation}\label{eq:G-support}
 \supp\widehat G_j\subset I_j:=[M_j^2,2\kappa^2M_j^2].
\end{equation}
We claim that any given real number belongs to at most \(24\)
of the intervals \(I_j\), \(j\ge0\). Indeed, suppose that
\(25\) distinct intervals contain a common point. Let \(j_-\)
and \(j_+\) denote the smallest and largest corresponding
indices, respectively. Then \(j_+-j_-\ge24\). Hence
\(M_{j_+}^2\le2\kappa^2M_{j_-}^2\), which  yields \(\kappa^{46}\le2\).
This contradicts \(\kappa^{46}>2\).  Thus, for every \(m\in\mathbb N\), at most \(25\) sets \(\operatorname{supp}\widehat G_j\) with \(j\in J\) contain \(m\),
 including
that of \(G_{-1}\).

By \eqref{eq:square-decomposition} and Parseval's identity, we have
\begin{equation}\label{eq:F-overlap}
\|f\|_4^4
=\|f^2\|_2^2
=\sum_{m\in\mathbb Z}\left|\sum_{j\in J}\widehat G_j(m)\right|^2
\le25\sum_{m\in\mathbb Z}\sum_{j\in J}|\widehat G_j(m)|^2
=25\sum_{j\in J}\|G_j\|_2^2,
\end{equation}
where the inequality follows from the Cauchy--Schwarz
inequality and the overlap bound established above.

Write \(f_j+2P_j=\sum_{n=1}^N c_n\e(n^2t)\).
By construction, \(0\le c_n\le2a_n\) for every
\(1\le n\le N\). Thus, by H\"older's inequality and \eqref{eq:fourth-moment-comparison}, we obtain
\[
  \|G_j\|_2^2
  \le \|f_j\|_4^2\|f_j+2P_j\|_4^2
  \le 4\|f_j\|_4^2\|f\|_4^2.
\]
Substituting into \eqref{eq:F-overlap} and using
\eqref{eq:sum-local-norms}, we obtain
\[
\|f\|_4^4
\le100\|f\|_4^2\sum_{j\in J}\|f_j\|_4^2
\le10000(\log N)^{1/2}\,S\|f\|_4^2.
\]
For \(f\ne0\), dividing by \(\|f\|_4^2\), taking square roots,
and using \(S=\|f\|_2^2\) gives \eqref{eq:bourgain-cor}.
The case \(f=0\) is immediate.

Taking \(a_n=1\) gives
\(\|f\|_2= N^{1/2}\), so \eqref{eq:bourgain-lower} forces the exponent
to be at least \(1/4\).
\end{proof}

\subsection{Proof of Theorem~\ref{thm:short}}
\begin{proof}
Put \(H=N^\gamma\). If \(H<64\), then \([N,N+H]\) contains at
most \(64\) integers. By the Cauchy--Schwarz inequality  and Parseval's identity,
\(\|f\|_\infty\le 8\|f\|_2\), and hence
\[
 \|f\|_4^4
 \le \|f\|_\infty^2\|f\|_2^2
 \le 64\|f\|_2^4.
\]

Now suppose that \(H\ge64\). Set \(h=H/64\) and \(M_j=N+(j-1)h\) for \(1\le j\le64\).
For \(1\le j<64\), let \(X_j=[M_j,M_j+h)\cap\N\),
and let \(X_{64}=[M_{64},N+H]\cap\N\).
These sets partition \([N,N+H]\cap\N\).
 Set
\[
  f_j(t)=\sum_{n\in X_j}a_n\e(n^2t),
  \qquad 1\le j\le64,
\]
so that \(f=\sum_{j=1}^{64}f_j\). 
Since \(H\ge64\) and \(H=N^\gamma\le N\le M_j\), we have
\[
  1\le h=\frac{H}{64}\le\frac{M_j}{64}.
\]
Thus Proposition~\ref{pro:window} applies to each
\(X_j\subset[M_j,M_j+h]\cap\N\). Moreover,
\(h\le N^\gamma\le(2M_j)^\gamma\), so
\(  \log(2M_j/h)\ge(1-\gamma)\log(2M_j).\)
We therefore obtain
\[
  \|f_j\|_4^4
  \le 16\,\frac{\log(2M_j)}{\log(2M_j/h)}\,\|f_j\|_2^4
  \le \frac{16}{1-\gamma}\,\|f_j\|_2^4.
\]
Hence, by the triangle inequality and the Cauchy--Schwarz inequality, we have
\[
 \|f\|_4
 \le \sum_{j=1}^{64}\|f_j\|_4
 \le 8\left(\frac{16}{1-\gamma}\right)^{1/4}
       \left(\sum_{j=1}^{64}\|f_j\|_2^2\right)^{1/2}
 = 16(1-\gamma)^{-1/4}\|f\|_2,
\]
where the last equality follows from the disjoint frequency
supports of the \(f_j\). 

Combining the two cases proves \eqref{eq:short-cor}.
\end{proof}

\section{Arithmetic preliminaries}\label{sec:arithmetic}
To prove Proposition~\ref{pro:window}, we need two
arithmetic estimates. The first gives a lower bound
for the quadratic form of the corrected divisor kernel, while the second
controls the product of two gcds arising from the
two pairings of a square-sum relation. The correction in the first estimate is needed to
cancel the common gcd that appears in the second
estimate.
\subsection{A reflected divisor projection}

For positive integers \(x<y\), the square difference
\(d=y^2-x^2\) factors as \(d=(y-x)(y+x)\), so
\(V=x+y\) is a positive divisor of \(d\).
The following lemma gives a lower bound for the quadratic form
associated with the \emph{corrected divisor kernel} \(H_{ij}\)
defined below.
The denominator \(\log d\) is essential for retaining
the dependence on the interval width through the bound
\(d\leq H(2M+H)\). 

For a prime \(p\) and a positive integer \(a\), let
\(\nu_p(a)\) denote the exponent of \(p\) in the prime
factorization of \(a\).
For positive integers \(a_1,\ldots,a_r\), with
\(g=\gcd(a_1,\ldots,a_r)\), we have, for every prime \(p\),
\begin{equation}\label{eq:gcd-valuations}
 \nu_p(g)=\min_{1\le j\le r}\nu_p(a_j).
\end{equation}

\begin{lemma}\label{lem:projection}
Let \(d>1\) be an integer, let \((V_i)_{i\in I}\) be a finite list
of positive divisors of \(d\), with repetitions allowed, and let \((b_i)_{i\in I}\) be arbitrary real numbers. Put
\[
 F_i=\gcd(V_i,d/V_i),\qquad
 H_{ij}=\log\gcd(V_i,V_j)-\frac12\log\gcd(F_i,F_j).
\]
Then
\begin{equation}\label{eq:projection}
 \sum_{i,j\in I}b_i b_j H_{ij}
 \ge\frac{\bigl(\sum_{i\in I}b_i\log V_i\bigr)^2}{\log d}.
\end{equation}

\end{lemma}

\begin{proof}
By the fundamental theorem of arithmetic, write 
\[
 d=\prod_{p\mid d}p^{e_p},
\]
where $p$ ranges over the prime divisors of $d$ and each $e_p$ is
a positive integer. Consider
the finite-dimensional real inner product space
\(\mathcal H=\bigoplus_{p\mid d}\R^{e_p},\) equipped with the standard inner product
\[
\langle x,y\rangle
=\sum_{p\mid d}\sum_{r=1}^{e_p}x_{p,r}y_{p,r},
\]
where \(x_{p,r}\) denotes the \(r\)-th coordinate of the
\(p\)-block of \(x\), which belongs to \(\mathbb R^{e_p}\).
For $V\mid d$, define a vector $v(V)\in\mathcal H$ by
\[
 v(V)_{p,r}
 =\sqrt{\log p}\,\boldsymbol1_{\{1\le r\le\nu_p(V)\}},
 \qquad 1\le r\le e_p,
\]
where \(\boldsymbol1\) denotes the indicator function.

By \eqref{eq:gcd-valuations}, we obtain
\begin{align}  \label{eq:divisor-inner}
 \langle v(V_i),v(V_j)\rangle
 &=\sum_{p\mid d}
     \min\{\nu_p(V_i),\nu_p(V_j)\}\log p\notag\\
 &=\sum_{p\mid d}\nu_p(\gcd(V_i,V_j))\log p
 =\log\gcd(V_i,V_j).
\end{align}
Set $z=v(d)$. Then
\begin{equation}\label{eq:z-inner}
\langle v(V_i),z\rangle=\log V_i,
\qquad
\|z\|^2=\log d>0.
\end{equation}

Define a linear operator \(T\) on \(\mathcal H\) by
reversing the coordinates within each \(p\)-block:
\[
 (Tx)_{p,r}=x_{p,e_p+1-r}.
\]
It is straightforward to check that \(T\) is self-adjoint and
satisfies \(T^2=\mathrm{Id}\). In particular, \(T\) is
orthogonal and \(Tz=z\).  Hence
\[
 P_+=\frac{\mathrm{Id}+T}{2},\qquad
 P_-=\frac{\mathrm{Id}-T}{2}
\]
are mutually orthogonal self-adjoint projections.
Let
\[
 v_i^-=P_-v(V_i),\qquad
 m_{i,p}=\min\{\nu_p(V_i),e_p-\nu_p(V_i)\}.
\]
Since $\nu_p(d/V_i)=e_p-\nu_p(V_i)$,
\eqref{eq:gcd-valuations} yields
\begin{equation}\label{eq:f-valuation}
 m_{i,p}=\nu_p(\gcd(V_i,d/V_i))=\nu_p(F_i).
\end{equation}
A direct computation in each \(p\)-block gives
\begin{equation}\label{eq:antisymmetric-coordinates}
 (v_i^-)_{p,r}
 =
 \begin{cases}
  \sqrt{\log p}/2,&1\le r\le m_{i,p},\\
  -\sqrt{\log p}/2,&e_p+1-m_{i,p}\le r\le e_p,\\
  0,&\text{otherwise}.
 \end{cases}
\end{equation}
Thus, by \eqref{eq:antisymmetric-coordinates},
\eqref{eq:f-valuation}, and \eqref{eq:gcd-valuations}, we have
\begin{equation} \label{eq:reflected-inner} 
    \langle v_i^-,v_j^-\rangle
 =\frac12\sum_{p\mid d}
       \min\{m_{i,p},m_{j,p}\}\log p
 =\frac12\log\gcd(F_i,F_j).
\end{equation}

Write \(v_i^+=P_+v(V_i)\). Since \(P_+\) and \(P_-\)
are mutually orthogonal projections, we have
\[
 \langle v(V_i),v(V_j)\rangle
 =\langle v_i^+,v_j^+\rangle+\langle v_i^-,v_j^-\rangle.
\]
Substituting \eqref{eq:divisor-inner} and
\eqref{eq:reflected-inner} into this identity proves
\begin{equation}\label{eq:projected-gram}
 H_{ij}=\langle v_i^+,v_j^+\rangle.
\end{equation}
Since \(P_+\) is self-adjoint and \(P_+z=z\), it follows
from \eqref{eq:z-inner} that
\[
\left\langle\sum_{i\in I}b_i v_i^+,z\right\rangle
=\left\langle\sum_{i\in I}b_i v(V_i),z\right\rangle
=\sum_{i\in I}b_i\log V_i.
\]
Thus, by \eqref{eq:projected-gram}, the Cauchy--Schwarz inequality,
and \eqref{eq:z-inner},
we obtain
\[
\sum_{i,j\in I}b_i b_jH_{ij}
=\left\|\sum_{i\in I}b_i v_i^+\right\|^2
\ge
\frac{\left\langle\sum_{i\in I}b_i v_i^+,z\right\rangle^2}
{\|z\|^2}
=\frac{\bigl(\sum_{i\in I}b_i\log V_i\bigr)^2}{\log d}.
\]
This proves \eqref{eq:projection}.
\end{proof}

\subsection{Two coupled pairings of a square-sum relation}\label{sec:coupled-pairings}
Let \((x,y)\) and \((u,v)\) be two distinct representations of
\(d>0\) as a difference of squares, so that
\(y^2-x^2=v^2-u^2=d\). In the proof of
Proposition~\ref{pro:window}, after reducing to nonnegative
coefficients, we assign the weight \((a_xa_y)(a_ua_v)\) to
the pairing \(\{(x,y),(u,v)\}\).

Four positive integers \(\alpha<\beta<\gamma<\delta\) satisfying
\(\alpha^2+\delta^2=\beta^2+\gamma^2\) give rise to two pairings,
each corresponding to a different square difference:
\[
\begin{aligned}
  \{(\alpha,\beta),(\gamma,\delta)\}
  &\qquad\text{for } d_1=\beta^2-\alpha^2=\delta^2-\gamma^2,\\
  \{(\alpha,\gamma),(\beta,\delta)\}
  &\qquad\text{for } d_2=\gamma^2-\alpha^2=\delta^2-\beta^2.
\end{aligned}
\]
Both pairings have weight \(a_\alpha a_\beta a_\gamma a_\delta\),
so we estimate their contributions together. The resulting
estimate involves the product \(\ell_1\ell_2\), where
\[
  \ell_1=\gcd(\alpha+\beta,\gamma+\delta),\qquad
  \ell_2=\gcd(\alpha+\gamma,\beta+\delta).
\]
The following lemma bounds \(\ell_1\ell_2\) in terms of
the common gcd and the sum of the four roots.

\begin{lemma}\label{lem:joint-gcd}
    Let $\alpha<\beta<\gamma<\delta$ be positive integers satisfying
\begin{equation}\label{eq:square sum}
     \alpha^2+\delta^2=\beta^2+\gamma^2.
\end{equation}
Define
\[
 g=\gcd(\alpha,\beta,\gamma,\delta),\qquad
 T_0=\alpha+\beta+\gamma+\delta.
\]
Then
\begin{equation}\label{eq:joint-gcd}
 \ell_1\ell_2\le2gT_0.
\end{equation}
\end{lemma} 
\begin{proof}
Write \(A=\alpha+\beta\) and \(C=\alpha+\gamma\).
Since \(\gamma+\delta=T_0-A\) and \(\beta+\delta=T_0-C\), we have
\[
  \ell_1=\gcd(A,T_0-A)=\gcd(A,T_0),
  \qquad
  \ell_2=\gcd(C,T_0-C)=\gcd(C,T_0).
\]
Thus \(\ell_1\) divides both \(A\) and \(T_0\), while \(\ell_2\)
divides both \(C\) and \(T_0\). It follows that \(L=\ell_1\ell_2\)
divides each of \(AC\), \(T_0A\), \(T_0C\), and \(T_0^2\).

By \eqref{eq:square sum},
\[
  \begin{aligned}
    T_0(T_0-2\delta)
      &= (\alpha+\beta+\gamma)^2-\delta^2 \\
      &= (\alpha+\beta+\gamma)^2
         -(\beta^2+\gamma^2-\alpha^2) \\
      &= 2(\alpha+\beta)(\alpha+\gamma)
       = 2AC.
  \end{aligned}
\]
Hence \(L\mid 2T_0\delta\), since \(2T_0\delta=T_0^2-2AC\).
Now \(\gamma=T_0-A-\delta\) and \(\beta=T_0-C-\delta\),
so \(L\mid 2T_0\gamma\) and \(L\mid 2T_0\beta\).
Since \(\alpha=A-\beta\), we also have \(L\mid 2T_0\alpha\).
It follows that
\[
L\mid\gcd(2T_0\alpha,2T_0\beta,2T_0\gamma,2T_0\delta).
\]
Since \(\gcd(2T_0\alpha,2T_0\beta,2T_0\gamma,2T_0\delta)=2gT_0\),
we conclude that \(\ell_1\ell_2=L\le 2gT_0\).
\end{proof}

\begin{remark}
The factor $2$ in \eqref{eq:joint-gcd} is optimal. Indeed,
$(\alpha,\beta,\gamma,\delta)=(3,7,9,11)$ is strictly increasing
and satisfies $3^2+11^2=7^2+9^2$.
Its associated quantities are
\[
 g=1,\qquad T_0=30,\qquad
 \ell_1=\gcd(10,20)=10,\qquad
 \ell_2=\gcd(12,18)=6.
\]
Thus $\ell_1\ell_2=60=2gT_0$. 
\end{remark}

\section{Proof of Proposition~\ref{pro:window}}\label{sec:local}

We prove Proposition~\ref{pro:window} by comparing lower
and upper bounds for a weighted kernel sum. The lower
bound follows from Lemma~\ref{lem:projection}, while
the upper bound is obtained by classifying pairs of
representations according to their common endpoints.
The contribution from four distinct roots is controlled
by Lemma~\ref{lem:joint-gcd}. 

\begin{proof}[Proof of Proposition~\ref{pro:window}]
By \eqref{eq:fourth-moment-comparison}, we may assume that
\(a_n\ge0\) for every \(n\in X\). Expanding the square, we obtain
\begin{align*}
  \left|\sum_{n\in X}a_n\e(n^2t)\right|^2
  &= \sum_{n\in X}a_n^2
     +\sum_{\substack{x,y\in X\\x<y}}
      a_xa_y\bigl(\e((y^2-x^2)t)+\e((x^2-y^2)t)\bigr)\\
  &= S+\sum_{d\in\mathcal D}\sum_{(x,y)\in\mathcal P_d}
       a_xa_y\bigl(\e(dt)+\e(-dt)\bigr)\\
  &= S+\sum_{d\in\mathcal D}R_d\bigl(\e(dt)+\e(-dt)\bigr),
\end{align*}
where
\[
  S=\sum_{n\in X}a_n^2,\qquad
  \mathcal D=\{y^2-x^2:x,y\in X,\ x<y\},
\]
and, for each \(d\in\mathcal D\),
\[
  \mathcal P_d=\{(x,y)\in X^2:x<y,\ y^2-x^2=d\},\qquad
  R_d=\sum_{(x,y)\in\mathcal P_d}a_xa_y.
\]
By Parseval's identity,
\begin{equation}\label{eq:moment-energy}
  \left\|\sum_{n\in X}a_n\e(n^2t)\right\|_4^4
  = S^2+2\sum_{d\in\mathcal D}R_d^2.
\end{equation}
We proceed in three steps to bound
\(\sum_{d\in\mathcal D}R_d^2\) in terms of \(S^2\).

\medskip
\noindent\textit{Step 1. The kernel sum and its lower bound.}
For \(d\in\mathcal D\) and \(i=(x,y)\in\mathcal P_d\), set
\[
  b_i=a_xa_y,\qquad V_i=x+y,\qquad F_i=\gcd(x+y,y-x).
\]
Since \(d=(y-x)V_i\), we have \(V_i\mid d\) and
\(F_i=\gcd(V_i,d/V_i)\). For \(i,j\in\mathcal P_d\), define
\[
  H_{ij}=\log\gcd(V_i,V_j)-\frac12\log\gcd(F_i,F_j),
\]
and let
\[
  K=\sum_{d\in\mathcal D}\sum_{i,j\in\mathcal P_d}b_i b_j H_{ij}.
\]

Every \(d\in\mathcal D\) satisfies
\begin{equation}\label{eq:d-bound}
  2M<d\le H(2M+H).
\end{equation}
Indeed, \(x\ge M\) and \(y\le M+H\) give
\(d=y^2-x^2\le(M+H)^2-M^2=H(2M+H)\).
The strict lower bound follows from \(y-x\ge1\) and \(x+y>2M\).

Applying Lemma~\ref{lem:projection} for each \(d\in\mathcal D\)
and using \(b_i\ge0\), \(V_i\ge2M\), and \eqref{eq:d-bound},
we have
\begin{equation}\label{eq:K-lower}
K\ge
\sum_{d\in\mathcal D}
\frac{\left(\sum_{i\in\mathcal P_d}b_i\log V_i\right)^2}{\log d}
\ge
C_M\sum_{d\in\mathcal D}R_d^2,
\end{equation}
where
\[
  C_M=\frac{\log^2(2M)}{\log(H(2M+H))}.
\]

\medskip
\noindent\textit{Step 2. An upper bound for the kernel sum.}
For each \(d\in\mathcal D\), we separate the terms in \(K\) according to whether the two representations \(i,j\in\mathcal P_d\)
are identical, share exactly one endpoint, or have four distinct endpoints.

Define
\[
\begin{aligned}
  \mathcal A
  &=\{(x,y,z)\in X^3:x<y<z,\ x^2+z^2=2y^2\},\\
  \mathcal Q
  &=\{(\alpha,\beta,\gamma,\delta)\in X^4:
      \alpha<\beta<\gamma<\delta,\
      \alpha^2+\delta^2=\beta^2+\gamma^2\},
\end{aligned}
\]
and set
\[
\begin{aligned}
  D&=\sum_{\substack{x,y\in X\\x<y}}a_x^2a_y^2
    =\frac12\left(S^2-\sum_{n\in X}a_n^4\right)
    \le\frac{S^2}{2},\\
  Z&=\sum_{(x,y,z)\in\mathcal A}a_xa_y^2a_z,\qquad
  W=\sum_{(\alpha,\beta,\gamma,\delta)\in\mathcal Q}
      a_\alpha a_\beta a_\gamma a_\delta.
\end{aligned}
\]
Since \(2a_xa_z\le a_x^2+a_z^2\), we have
\[
  Z\le
  \frac12\sum_{(x,y,z)\in\mathcal A}a_x^2a_y^2
  +\frac12\sum_{(x,y,z)\in\mathcal A}a_y^2a_z^2.
\]
For fixed \(x,y\), the relation \(z^2=2y^2-x^2\) determines
at most one positive integer \(z\). Similarly, for fixed \(y,z\),
it determines at most one positive integer \(x\). Thus each sum
is bounded by \(D\), and hence 
\begin{equation} \label{Z and D}
    Z\le D.
\end{equation}

For fixed \(d\in\mathcal D\),  the smaller endpoint of a representation
in \(\mathcal P_d\) determines the larger one, and conversely.
Thus, if two distinct representations in \(\mathcal P_d\) share an endpoint, their pairing has the form \(\{(x,y),(y,z)\}\), with \(x<y<z\). Since \(y^2-x^2=z^2-y^2=d\), we have
\(x^2+z^2=2y^2\), so \((x,y,z)\in\mathcal A\).
Conversely, each triple \((x,y,z)\in\mathcal A\) determines the pairing \(\{(x,y),(y,z)\}\) at the unique difference \(d=y^2-x^2=z^2-y^2\). Thus, as \(d\) ranges over \(\mathcal D\),
the pairings with a common endpoint are in one-to-one
correspondence with the triples in \(\mathcal A\). The pairing associated with \((x,y,z)\) has weight 
\(a_xa_y^2a_z\).

Now consider a pairing of two representations in \(\mathcal P_d\)
with four distinct endpoints \(\alpha<\beta<\gamma<\delta\).
Since \(\delta^2-\alpha^2>\gamma^2-\beta^2\), the representations
\((\alpha,\delta)\) and \((\beta,\gamma)\) cannot form a pairing.
Thus the pairing must be one of the following:
\[
\begin{aligned}
  \{(\alpha,\beta),(\gamma,\delta)\}
  &\qquad\text{with } \beta^2-\alpha^2=d=\delta^2-\gamma^2,\\
  \{(\alpha,\gamma),(\beta,\delta)\}
  &\qquad\text{with } \gamma^2-\alpha^2=d=\delta^2-\beta^2.
\end{aligned}
\]
Rearranging either equality gives
\(\alpha^2+\delta^2=\beta^2+\gamma^2\), so
\((\alpha,\beta,\gamma,\delta)\in\mathcal Q\).
Conversely, fix 
\((\alpha,\beta,\gamma,\delta)\in\mathcal Q\).
Rearranging \(\alpha^2+\delta^2=\beta^2+\gamma^2\) gives
\[
\begin{aligned}
  \beta^2-\alpha^2 &= \delta^2-\gamma^2 = d_1,\\
  \gamma^2-\alpha^2 &= \delta^2-\beta^2 = d_2.
\end{aligned}
\]
The first equality gives the pairing
\(\{(\alpha,\beta),(\gamma,\delta)\}\) at \(d_1\), and the
second gives the pairing \(\{(\alpha,\gamma),(\beta,\delta)\}\)
at \(d_2\). Since \(d_1<d_2\), these pairings occur at distinct
values of \(d\). Thus each quadruple in \(\mathcal Q\) gives
exactly two pairings in the sum over \(d\), each with weight
\(a_\alpha a_\beta a_\gamma a_\delta\).

Each pairing \(\{i,j\}\) occurs in \(K\) through the two ordered
pairs \((i,j)\) and \((j,i)\). Since \(H_{ij}=H_{ji}\), their
combined contribution is \(2b_i b_jH_{ij}\). Together with the
diagonal terms, this gives the decomposition
\[
\begin{aligned}
  K
  &=\sum_{d\in\mathcal D}\sum_{i\in\mathcal P_d}b_i^2H_{ii}+2\sum_{(x,y,z)\in\mathcal A}
       a_xa_y^2a_z H_{(x,y),(y,z)}\\
  &\quad+2\sum_{(\alpha,\beta,\gamma,\delta)\in\mathcal Q}
       a_\alpha a_\beta a_\gamma a_\delta
       \bigl(H_{(\alpha,\beta),(\gamma,\delta)}
            +H_{(\alpha,\gamma),(\beta,\delta)}\bigr)\\
  &=:K_1+K_2+K_3.
\end{aligned}
\]

Let \(L_M=\log(2(M+H))\). Since \(F_i\ge1\) and
\(V_i\le 2(M+H)\), we have
\[
  H_{ii}=\log V_i-\tfrac12\log F_i\le L_M.
\]
Hence
\[
  K_1\le L_M\sum_{d\in\mathcal D}\sum_{i\in\mathcal P_d}b_i^2
      =L_M D.
\]
For \(K_2\), the bound
\(H_{(x,y),(y,z)}\le \log\gcd(x+y,y+z)\le L_M\) gives
\[
  K_2\le 2L_M Z.
\]
Finally, to estimate \(K_3\), fix
\((\alpha,\beta,\gamma,\delta)\in\mathcal Q\)
and let \(g,T_0,\ell_1,\ell_2\) be as in Section~\ref{sec:coupled-pairings}.
Since \(g\) divides each of \(\alpha,\beta,\gamma,\delta\), it
also divides the sum and difference of any two of them. Hence
\(g\) divides each of \(F_{(\alpha,\beta)}\), \(F_{(\gamma,\delta)}\),
\(F_{(\alpha,\gamma)}\), and \(F_{(\beta,\delta)}\).
By the definition of \(H_{ij}\) and Lemma~\ref{lem:joint-gcd},
we obtain
\[
\begin{aligned}
  H_{(\alpha,\beta),(\gamma,\delta)}
  +H_{(\alpha,\gamma),(\beta,\delta)}
  &\le \log\ell_1+\log\ell_2-\log g\\
  &\le \log(2T_0)\le B_M,
\end{aligned}
\]
where \(B_M=\log(8(M+H))\) and the last inequality follows from
\(T_0\le 4(M+H)\). Consequently,
\[
  K_3\le 2B_MW.
\]

Combining the estimates for \(K_1\), \(K_2\), and \(K_3\), we obtain
\begin{equation}\label{eq:K-upper}
  K\le L_M(D+2Z)+2B_MW.
\end{equation}

\medskip
\noindent\textit{Step 3. An upper bound for \(\sum_{d\in\mathcal D}R_d^2\).}
Replacing \(H_{ij}\) by \(1\) in the decomposition of \(K\)
from Step~2 gives
\[
  \sum_{d\in\mathcal D}R_d^2=D+2Z+4W.
\]
Hence,
\(4W=\sum_{d\in\mathcal D}R_d^2-(D+2Z)\).
Substituting this into \eqref{eq:K-upper} and using
\eqref{eq:K-lower}, we obtain
\begin{equation}\label{eq:Rd-upper-0}
  (2C_M-B_M)\sum_{d\in\mathcal D}R_d^2
  \le (2L_M-B_M)(D+2Z).
\end{equation}
To bound \(2C_M-B_M\) from below, set
\[
  u=\log(2M),\quad v=\log(2M/H),\quad
  \eta=\log(1+H/(2M)),\quad \zeta=\log(1+H/M).
\]
Then
\[
  C_M=\frac{u^2}{2u-v+\eta},\qquad
  L_M=u+\zeta,\qquad B_M=u+2\log 2+\zeta.
\]
Since \(u\ge v\ge 7\log 2\), \(0\le\eta\le 1/128\), and
\(0\le\zeta\le 1/64\), we have
\[
  0<2u-v+\eta\le 2u,\qquad
  2\log 2\le \frac{2v}{7},\qquad
  \frac{\eta}{2}+\zeta\le \frac{5}{256}\le \frac{v}{70}.
\]
Hence
\begin{equation}\label{eq:margin}
  2C_M-B_M
  = \frac{u(v-\eta)}{2u-v+\eta}-2\log 2-\zeta
  \ge \frac{v}{2}-2\log 2-\frac{\eta}{2}-\zeta
  \ge \frac{v}{5}.
\end{equation}
Since \(2L_M-B_M=u+\zeta-2\log 2\le u\), combining
\eqref{eq:Rd-upper-0} and \eqref{eq:margin} with
\eqref{Z and D} and \(D\le S^2/2\) gives
\begin{equation}\label{eq:Rd-upper}
  \sum_{d\in\mathcal D}R_d^2
  \le \frac{5u}{v}(D+2Z)
  \le \frac{15u}{2v}S^2.
\end{equation}

Substituting \eqref{eq:Rd-upper} into \eqref{eq:moment-energy}
and using \(u/v\ge 1\), we obtain
\[
  \left\|\sum_{n\in X}a_n\e(n^2t)\right\|_4^4
  \le \left(1+\frac{15u}{v}\right)S^2
  \le 16\,\frac{u}{v}\,S^2.
\]
This proves \eqref{eq:window}.

\end{proof}

\end{document}